\documentclass[11pt,reqno]{amsart}
\usepackage[T1]{fontenc}
\usepackage[utf8]{inputenc} 
\usepackage{lmodern}
\usepackage[english]{babel}
\usepackage{microtype}

\usepackage[%
    a4paper,
	left=2.5cm,       
	right=2.5cm,      
	top=3.5cm,        
	bottom=3.5cm,     
	heightrounded,    
	bindingoffset=0mm 
]{geometry}

\usepackage{graphicx} 
\usepackage{float} 

 \usepackage[parfill]{parskip} 
 
\usepackage{booktabs} 
\usepackage{array} 
\usepackage{paralist} 
\usepackage{verbatim} 
\usepackage{subfig} 
\usepackage{mathrsfs}
\usepackage{amssymb}
\usepackage{xcolor}
\usepackage{amsthm}
\usepackage{amsmath,amsfonts,amssymb,esint,hyperref}
\usepackage[noabbrev, capitalize]{cleveref}

\usepackage{autonum}

\usepackage{graphics,color}
\usepackage{enumerate, enumitem}
\usepackage{mathtools,centernot}
\usepackage{cases}
\usepackage{amsrefs}
\usepackage{bbm}
\usepackage{xfrac}

\usepackage{bookmark}

\newtheorem{theorem}{Theorem}[section]
\newtheorem{lemma}[theorem]{Lemma}

\newtheorem{definition}[theorem]{Definition}
\newtheorem{proposition}[theorem]{Proposition}
\newtheorem{remark}[theorem]{Remark}

\numberwithin{equation}{section}

\newcommand{\T}{\ensuremath{\mathbb{T}}}

\newcommand{\eps}{\varepsilon}

\renewcommand{\MR}[1]{} 

\usepackage{color, graphicx}
\usepackage{mathrsfs, dsfont}

\usepackage[]{hyperref}
\hypersetup{
    colorlinks=true,       
    linkcolor=red,          
    citecolor=blue,        
    filecolor=red,      
    urlcolor=cyan           
}

\def\div{\mathop{\rm div}\nolimits}    
 
\newcommand{\be}{\begin{equation}}
\newcommand{\ee}{\end{equation}}

\title{Uniqueness of Leray Solutions to Critical Dissipative SQG for Generic Supercritical Initial Data}

\date{\today}


\author[U. K. Yuzbasioglu]{Utku Kemal Yuzbasioglu}
\address[U. K. Yuzbasioglu]{Gran Sasso Science Institute, viale Francesco Crispi, 7, 67100 L’Aquila, Italy}
\email{utkukemal.yuzbasioglu@gssi.it}

\begin{document}

\begin{abstract}
We consider the critical dissipative SQG equation. By a celebrated result of Caffarelli and Vasseur,  Leray solutions stemming from $L^2$ initial data can possibly bifurcate only at the initial time. On the other hand, following the Vishik's instability mechanism, it has been recently proved that such bifurcation can happen in the forced case. Here we prove that non-uniqueness can be prevented generically in the datum and in the forcing. Generic is understood in the Baire category sense. 

\end{abstract}

\maketitle

\section{Introduction}
Consider the critical dissipative Surface Quasi-Geostrophic equation
\begin{equation}
\label{eq:SQG} \tag{cSQG}
\left\{\begin{array}{l}
\partial_t\theta + u\cdot\nabla \theta + (-\Delta)^\frac{1}{2}\theta = f \\ 
u = \mathcal R^\perp \theta\\
\theta(\cdot,0)=\theta_0
\end{array}\right. 
\end{equation}
posed on $\T^2\times [0,\infty)$. Here $\mathcal R^\perp := \nabla^\perp (-\Delta)^{-\frac{1}{2}}$ is the orthogonal Riesz transform, $\theta_0$ is the initial datum and $f$ is the external body force. This model, which describes certain geophysical flows, was originally proposed in \cite{PhysRevLett.89.184501}.

In this note, we specifically consider initial data $\theta_0 \in L^2(\mathbb{T}^2)$ and forces $f \in L^2_{loc}([0,\infty)\times \mathbb{T}^2)$. By a simple scaling argument, one can see that $L^\infty(\mathbb{T}^2)$ is the critical Lebesgue space for the \eqref{eq:SQG} and consequently, the initial datum we consider belongs to the supercritical setting. For every $\theta_0 \in L^2(\mathbb{T}^2)$, existence of Leray type weak solutions in the class $L^2_{loc} ([0,\infty);\dot H^\frac{1}{2} (\T^2)) \cap L^\infty_{loc}([0,\infty);L^2(\T^2))$ (see Definition \ref{def : Leray}) to \eqref{eq:SQG} can be established via the standard compactness arguments as in \cite{Leray}. The natural follow-up question is that whether one can establish the uniqueness of solutions in the same class. For sufficiently small  $\theta_0 \in L^\infty (\T^2) \cap H^2 (\T^2)$, i.e. for small critical initial data, it was proven in \cite{ConstantinCordobaWu} that the forceless equation has unique classical solutions globally in time. Moreover, if the dissipation term $(-\Delta)^\frac{1}{2}$ is taken to be $(-\Delta)^\alpha$ for $\alpha>\frac{1}{2}$ (which corresponds to the subcritical setting) in the equation, the smallness condition was recently shown to be removable in \cite{okazaki2026uniquenessdissipativesqgtimecontinuity}*{Theorem 1.2}. However, since $L^2(\T^2)$ initial data lie well below the critical class $L^\infty(\T^2)$, we do not expect uniqueness to hold in general. Indeed, non-uniqueness of solutions to \eqref{eq:SQG} in the Leray class with zero initial data was recently proven in \cite{mengual2026sharpnonuniquenessforced2d}*{Theorem 1.5} using the Vishik's approach from \cite{vishik1},\cite{vishik2}. See also \cite{GOLOVKIN1964212}, \cite{GOLOVKIN1965115}, \cite{https://doi.org/10.1112/jlms.70274} which exploit the Golovkin's trick. 

An important result of Caffarelli and Vasseur  \cite{CaffarelliVasseur2010} proved that Leray weak solutions of \eqref{eq:SQG} with $f=0$, stemming from $L^2$ initial data, are smooth for all positive times. The proof uses De Giorgi type techniques. This result was extended to the forced case for $f \in C^\infty([0,\infty) \times \mathbb{T}^2)$ (Check \cite{Friedlander2009}*{Remark 5.2} for a sketch of the proof). For smooth initial data, a very different proof was also given in \cite{KNV07} by means of a nonlocal maximum principle which allows to propagate the Lipschitz modulus of continuity in time. See also \cite{Kiselev2010} and \cite{sqginbounded} for related results. Hence, the bifurcation of Leray weak solutions can happen only at time $t=0$. The goal of this note is to show that there exists a topologically "large" set of initial data and forces such that \eqref{eq:SQG} has uniqueness. 

Given $\theta_0$ and $f$, we denote by $E(\theta_0,f)$ the set of Leray solutions to \eqref{eq:SQG} (see Definition \ref{def:solsets}).  Our main theorem reads as follows.

\begin{theorem}[Generic well-posedness]
 \label{T:gener}
 The following hold.
 
    \begin{enumerate}
        \item[(I)] \label{part: jointpart} There exists a residual set $\mathcal{G} \subseteq L^2(\mathbb{T}^2)\times L^2_{loc}([0,\infty)\times \mathbb{T}^2)$ such that  for every $(\theta_0,f) \in \mathcal{G}$, the corresponding set $E(\theta_0,f)$ of Leray solutions to \eqref{eq:SQG} is a singleton. Moreover, the unique solution $\theta$ belongs to $C([0,\infty);L^2(\mathbb{T}^2))$  and it satisfies the energy equality
    \begin{equation} \label{eq: en eq}
            \frac{1}{2}\lVert \theta(t) \rVert_{L^2} ^2 + \int^t_0 \lVert \theta(s) \rVert^2_{\dot H^{\frac{1}{2}}} \ ds = \frac{1}{2}\lVert \theta_0 \rVert_{L^2}^2 + \int^t_0 \langle \theta(s),f(s) \rangle_{L^2} ds 
        \end{equation}
    for all $t \geq 0$.
    \item[(II)]  \label{Fixedforce}For every fixed $f \in C^\infty([0,\infty) \times \mathbb{T}^2)$, there exists a residual set  of initial data $\mathcal{G}_f\subseteq L^2(\mathbb{T}^2)$ such that, for any $\theta_0\in \mathcal{G}_f$, the set $E(\theta_0,f)$ is a singleton.
    \item[(III)] For every $\theta_0 \in C^\infty(\mathbb{T}^2)$, there exists a residual set of forces $\mathcal G_{\theta_0}\subseteq L^2_{loc}([0,\infty) \times \mathbb{T}^2)$ such that, for any $f\in \mathcal{G}_{\theta_0}$, the set $E(\theta_0,f)$ is a singleton.
    \end{enumerate}
    \end{theorem}

The main argument is taken from \cite{galeati20262deulerequationswellposed} in which it has been proved that for the generic $L^2(\T^2)$ initial data, the 2D incompressible Euler equations have a $C ([0,\infty);L^2 (\T^2))$ global-in-time weak solution, unique in the class of admissible measure-valued solutions, which also preserves kinetic energy in time. As we pointed out before for the critical SQG equation, such generic well-posedness complements the groundbreaking works by Vishik \cite{vishik1}, \cite{vishik2} proving non-uniqueness in the forced case. As it was mentioned in \cite{galeati20262deulerequationswellposed}, the main tools needed for the proof are essentially two. The first is the existence of a countable dense set of initial data (and forces as well, in our setting) for which global well-posedness holds. Clearly, considering smooth objects work for both Euler and \eqref{eq:SQG}.  The second main ingredient is a quantitative stability result in the terms of the data yielding the weak-strong uniqueness of solutions. In the case of the Euler equations the stability estimate we are referring to can be found, for instance, in \cite{galeati20262deulerequationswellposed}*{Eq. 23} for dissipative solutions and for measure valued solutions (when the equality \cite{galeati20262deulerequationswellposed}*{Eq. 23} is combined with \cite{galeati20262deulerequationswellposed}*{Prop. 3.6}) , while in our case this is the content of Prop. \ref{lemma: smooth} below. It is also worth to point out that this exact scheme would work with subcritical dissipation, i.e. by replacing the dissipative term $(-\Delta)^\frac{1}{2}$ with any fractional Laplacian $(-\Delta)^\alpha$ for $\alpha>\frac12$. For simplicity, we have decided to work with the most interesting case $\alpha=\frac12$ lying at the edge of criticality. 

Comparing the different statements of Theorem \ref{T:gener}, a natural question  is whether part $(II)$ and $(III)$ could be deduced directly from part $(I)$. It is known \cite{borelsets}*{Theorem 3.5.16} that $\mathcal{I}_{\theta_0}:= \{f \in L^2_{\rm loc}([0,\infty)\times \mathbb{T}^2)\, |\, (\theta_0,f)\in \mathcal{G}\}$ is residual in $L^2_{\rm loc}([0,\infty)\times \mathbb{T}^2)$ for a residual set of initial data and, similarly, $\mathcal{I}_{f}:= \{ \theta_0 \in L^2(\mathbb{T}^2)\, |\, (\theta_0,f)\in \mathcal{G}\}$ is residual in $L^2(\T^2)$ for a residual set of forcings. Therefore, we cannot guarantee that the sets from parts (II) and (III) are residual for all smooth forces and initial data respectively. Hence, one needs to write down the statements separately, even though the proofs differ very little.

\section{Main definitions and tools}

To avoid confusions, let us start by recalling a few standard definitions. We will denote by $L^2_w(\T^2)$ the space of square-summable functions endowed with the weak topology.

\begin{definition} \label{def : Leray}
    A function $\theta$ is a Leray-type weak solution of \eqref{eq:SQG} corresponding to an initial data $\theta_0 \in L^2(\mathbb{T}^2)$ and external force $f \in L^2_{\text{loc}}([0,\infty)\times \mathbb{T}^2)$ if 
    \begin{enumerate}
        \item $\theta \in L^\infty_{loc}([0,\infty);L^2(\mathbb{T}^2)) \cap L^2_{\text{loc}}([0,\infty); \dot H^{\frac{1}{2}}(\mathbb{T}^2))$,
        \item For every test function $\varphi \in C_c^\infty([0,\infty) \times \mathbb{T}^2)$ it holds
        \begin{equation}
            \int^\infty_0 \int_{\mathbb{T}^2} \theta (\partial_t \varphi + \mathcal R^\perp \theta \cdot \nabla\varphi + (-\Delta)^\frac{1}{2}\varphi) \ dx  dt= - \int_{\mathbb{T}^2}\theta_0(x)\varphi(0,x) \ dx + \int^\infty_0 \int_{\mathbb{T}^2}f \varphi \ dxdt,
        \end{equation}
        \item $\theta \in C^0([0,\infty);L^2_w(\T^2))$ and it satisfies the inequality 
        \begin{equation} 
            \frac{1}{2}\lVert \theta(t) \rVert_{L^2} ^2 + \int^t_0 \lVert \theta(s) \rVert^2_{\dot H^{\frac{1}{2}}} \ ds \leq \frac{1}{2}\lVert \theta_0 \rVert_{L^2}^2 + \int^t_0 \langle \theta(s),f(s) \rangle_{L^2} ds \label{eq: L^2ineq}
        \end{equation}
        for all $t \geq 0$.
    \end{enumerate}
\end{definition}

 \begin{remark}\label{rem: Lerayeq}
    The inequality \eqref{eq: L^2ineq} can be in fact directly upgraded to the equality \eqref{eq: en eq} by just using $(1)$ and $(2)$. The proof follows by a DiPerna-Lions type commutator argument which, thanks to the $L^2_{loc}([0,\infty);\dot H^\frac12 (\T^2))$ regularity of the solution, shows that, for any globally Lipschitz function $\beta$, the quantity $\beta(\theta)$ satisfies a suitable energy equality. The identity \eqref{eq: en eq} is then obtained by letting $\beta (\theta)$ converging to $\theta^2$, which can be done with a sequence of globally Lipschitz functions.
\end{remark}

 As mentioned before, for all  $(\theta_0,f) \in L^2(\mathbb{T}^2) \times L^2_{loc}([0,\infty)\times \mathbb{T}^2)$ the existence of solutions as in Definition \ref{def : Leray} is a classical result. See, for instance, \cite{Res95} or \cite{Marchand2007} for the case of data in weaker spaces. Now, let us define a useful shorthand notation which was used in Theorem \ref{T:gener}.
 
\begin{definition}
    \label{def:solsets} We define the set of Leray solutions corresponding to a pair of initial datum and force $(\theta_0,f) \in L^2(\mathbb{T}^2 ) \times L^2_{\text{loc}}([0,\infty) \times \mathbb{T}^2)$, i.e. 
    \begin{equation}
            E(\theta_0,f)   := \{ \text{$\theta$ solves \eqref{eq:SQG} in the sense of Definition \ref{def : Leray}}\}.
    \end{equation}
\end{definition}

 Therefore, $E(\theta_0,f)$ is non-empty for all pairs of initial data $\theta_0 \in L^2(\mathbb{T}^2)$ and external forces $f \in L^2_{loc}([0,\infty)\times \mathbb{T}^2)$. As recently shown in \cite{mengual2026sharpnonuniquenessforced2d}, $E(\theta_0,f)$ might in general contain multiple distinct elements.

We first recall some known results that will be needed.

\begin{lemma}[Córdoba-Córdoba Inequality \cite{CordobaCordoba}]\label{lem:signlap}
 Fix $\alpha \in (0,1]$ and a convex function $\beta \in C^1(\mathbb{R})$. If $\theta \in L^\infty(\mathbb{T}^2) \cap \dot H^{2\alpha}(\mathbb{T}^2)$, then
 \begin{equation}
     \int_{\mathbb{T}^2} (-\Delta)^\alpha \theta(x) \beta'(\theta(x))\ dx \geq 0.
 \end{equation}
\end{lemma}

The main argument from \cite{KNV07} proving global well-posedness for \eqref{eq:SQG} in the case $f=0$ was later extended in \cite{Friedlander2009} including external forces.

\begin{lemma}[\cite{Friedlander2009}*{Lemma 5.2}]\label{lemma: smooth}
    There exists a constant $C>0$ such that, for any initial datum $\theta_0 \in C^\infty(\mathbb{T}^2)$ and any force $f \in C^\infty([0,\infty) \times \mathbb{T}^2)$, the unique smooth solution $\theta$ of \eqref{eq:SQG} satisfies
    \begin{equation}
        \lVert \nabla \theta(t) \rVert_{L^\infty} \leq C(\lVert \theta_0  \rVert_{L^\infty},\lVert \nabla \theta_0 \rVert_{L^\infty},\sup_{0\leq s \leq t}\lVert  f(s) \rVert_{L^\infty},\sup_{0\leq s \leq t}\lVert \nabla f(s) \rVert_{L^\infty})
    \end{equation}
    for all $t \geq 0$. 
\end{lemma}
We conclude by proving a necessary weak-strong uniqueness result. The weak-strong uniqueness argument used in  \cite{galeati20262deulerequationswellposed} for 2D incompressible Euler deals with dissipative solutions of Lions \cite{Lions1996-wu} and measure valued solutions of DiPerna-Majda \cite{DiPerna1987} with weak strong uniqueness arguments of Brenier-De Lellis-Székelyhidi \cite{Brenier2011}. However, we will need to use a DiPerna-Lions type commutator estimate \cite{DiPerna1989}, since the solutions only have weak derivatives of order $\frac 12$. 
\begin{proposition} \label{prop: wsuniq}
Fix a pair of initial data and force $(\theta_0,f) \in L^2(\mathbb{T}^2 ) \times L^2_{\text{loc}}([0,\infty) \times \mathbb{T}^2)$ and take any $\theta \in E(\theta_0,f)$. If $\eta $ is the unique smooth solution of \eqref{eq:SQG} corresponding to a (possibly different) pair of initial data and force $(\eta_0,g)  \in C^\infty(\mathbb{T}^2) \times C^\infty([0,\infty) \times \mathbb{T}^2)$, then 
    \begin{equation}
    \lVert  \theta(t) - \eta(t) \rVert^2_{L^2} \lesssim exp \left(\int^t_0 \lVert \nabla \eta(s) \rVert_{L^\infty} +1  \ ds \right) \Big[\lVert \theta_0 - \eta_0 \rVert_{L^2}^2 + \int^t_0 \lVert f(s)-g(s)\rVert_{L^2}^2 \ ds \Big] 
\end{equation}
for a.e. $t>0$.
\end{proposition}
\begin{proof}
    Consider the equation for the difference term $\theta-\eta$
\begin{equation}
\partial_t \Theta +  u \cdot\nabla\Theta +  U \cdot \nabla \eta + (-\Delta)^\frac{1}{2} \Theta = F \qquad \text{ in $\mathcal{D}'([0,\infty) \times \mathbb{T}^2)$}, \label{eq : diffeq}
\end{equation}
where we have used the shorthand notations
\begin{align}
    \Theta : = \theta-\eta \\
    U:=  u - v  \\
    F := f - g \\
    u = \mathcal{R}^\perp\theta\\
    v := \mathcal{R}^\perp\eta.
\end{align}
Mollifying \eqref{eq : diffeq} in space, we have the equality
\begin{equation}
\partial_t \Theta_{\varepsilon } +  u \cdot\nabla \Theta_{\varepsilon } +  \left( U \cdot \nabla \eta\right)_\eps + (-\Delta)^\frac{1}{2} \Theta_{\varepsilon } = F_{\varepsilon } + C_{\varepsilon } 
\end{equation}
where $(\cdot)_{\varepsilon } $ denotes a standard space mollification with kernel $\rho_{\varepsilon } = \frac{1}{\varepsilon^2}\rho(\frac{x}{\varepsilon})$ and $C_{\varepsilon }$ is the commutator
\begin{align}
    C_{\varepsilon } :=   u \cdot\nabla \Theta_{\varepsilon } -\div ( u \Theta)_{\varepsilon }.
\end{align}
Observe that all the terms excluding the time derivative are locally $L^\infty$ in time. Consequently, $\Theta_\eps$ is Lipschitz and differentiable a.e. in time. To estimate the $L^2$ norm of $\Theta_\eps$, we start by taking any convex, Lipschitz $ \beta\in C^1(\mathbb{R})$ (which will be approximating $|x|^2$) and we multiply the equation by $\beta'(\Theta_\varepsilon)$ to get
\begin{equation}
\partial_t\beta(\Theta_{\varepsilon }) +  u \cdot\nabla\beta(\Theta_{\varepsilon  }) + \beta'(\Theta_{\varepsilon  }) \Big (U \cdot \nabla \eta \Big)_{\varepsilon  } + \beta'(\Theta_{\varepsilon  }) (-\Delta)^\frac{1}{2} \Theta_{\varepsilon } =\beta'(\Theta_{\varepsilon  }) F_{\varepsilon  } + \beta'(\Theta_\varepsilon  )C_{\varepsilon}.
\end{equation}
Integrating the equation in space,
\begin{align}
    \frac{d}{dt}\int_{\mathbb{T}^2} \beta(\Theta_{\varepsilon  }(t,x)) \  dx  \leq \int_{\mathbb{T}^2} \beta'(\Theta_{\varepsilon  }) F_{\varepsilon  } + \beta'(\Theta_{\varepsilon })C_{\varepsilon  }-\beta'(\Theta_{\varepsilon  }) \Big (U \cdot \nabla \eta \Big)_{\varepsilon  } \ dx \label{eq : intspacemoll}
\end{align}
where we used Lemma \ref{lem:signlap} and the incompressibility of $ u$. Now, bounding the terms on the right-hand-side separately, 
\begin{align}
    \Big| \int_{\mathbb{T}^2} \beta'(\Theta_{\varepsilon }) \Big (U \cdot \nabla \eta \Big)_\varepsilon  \Big| \leq \lVert \nabla \eta \rVert_{L^\infty} \lVert U \rVert_{L^2} \lVert \beta'(\Theta_{\varepsilon  }) \rVert_{L^2} \label{epnbound1} \\ 
    \Big| \int_{\mathbb{T}^2} \beta'(\Theta_{\varepsilon  }) F_\varepsilon \Big| \leq  \lVert F_\varepsilon \rVert_{L^2} \lVert \beta'(\Theta_{\varepsilon  }) \rVert_{L^2} \label{epnbound2}\\ \Big| \int_{\mathbb{T}^2} \beta'(\Theta_{\varepsilon  }) C_\varepsilon \Big| \leq \lVert C_\varepsilon  \rVert_{L^1}  \lVert \beta'(\Theta_{\varepsilon  }) \rVert_{L^\infty}  \label{commmutator}
\end{align}
Since the Lipschitz norm of $\beta$ blows up while approximating $|x|^2$, one should show that the commutator term in the right-hand-side of \eqref{commmutator} vanishes as $\varepsilon \rightarrow 0$. Explicitly writing out the commutator, we get
\begin{align}
    C_\varepsilon(x) & = \int_{B_\varepsilon(0)} \Big( \Theta(x-y) - \Theta(x)\Big) \Big ( u(x) -  u(x-y) \Big) \cdot \nabla \rho_\varepsilon(y)\ dy  
\end{align}
using again the incompressibility of $ u$. Hence,
\begin{align}
     \lVert  C_\varepsilon  \rVert_{L^1}  & \lesssim  \lVert  \nabla\rho\rVert_{L^\infty} \frac{1}{\varepsilon^3}\int_{B_\varepsilon(0)}\int_{\mathbb{T}^2}   \Big | \Big(\Theta(x- y)-\Theta(x)\Big) \Big( u(x) -  u(x- y)\Big) \Big | \ dx \ dy \\ & \lesssim  
      \Big(\int_{B_\varepsilon(0)} \int_{\mathbb{T}^2}\frac{|\Theta(x- y)-\Theta(x) |^2} {|y|^{3}} \ dx \ dy \Big)^\frac{1}{2}  \Big( \int_{B_\varepsilon(0)}\int_{\mathbb{T}^2}    \frac{| u(x) -  u(x- y)|^2}{|y|^3 }  \ dx \ dy \Big)^\frac{1}{2}  
\end{align}
Observe that both fractions in the integral terms are in $L^1(\mathbb{T}^2\times \mathbb{T}^2)$ by the Slobodeckij characterization of Sobolev norm corresponding to the space $ H^\frac{1}{2}$. Therefore, by the Lebesgue Dominated Convergence, $ \lVert C_\varepsilon  \rVert_{L^1} \overset{\varepsilon \rightarrow 0}{\rightarrow} 0 $. Since $\beta$ is Lipschitz, $\lVert \beta'(\Theta_\varepsilon) \rVert_{L^\infty} \lesssim 1$ independently of $\varepsilon$. Hence the left-hand-side in \eqref{commmutator} vanishes as $\varepsilon \rightarrow 0$. Again, since $\beta$ is Lipschitz and $\beta'$ is continuous (and consequently, $\beta'(\theta_\varepsilon)\rightarrow \beta'(\theta)$ in $L^2(\mathbb{T}^2)$ possibly up to a subsequence), we can also show that the inequalities for the nonlinear term \eqref{epnbound1} and forcing term \eqref{epnbound2} hold in the limit $\varepsilon \rightarrow 0$, i.e.  
\begin{align}
    \Big| \int_{\mathbb{T}^2} \beta'(\Theta) U \cdot \nabla \eta  \Big| \leq \lVert \nabla \eta \rVert_{L^\infty} \lVert U \rVert_{L^2} \lVert \beta'(\Theta) \rVert_{L^2} \label{nbound1} \\ 
    \Big| \int_{\mathbb{T}^2} \beta'(\Theta) F \Big| \leq  \lVert F \rVert_{L^2} \lVert \beta'(\Theta) \rVert_{L^2}.  \label{nbound2}
\end{align}
We have achieved 
$$
\frac{d}{dt}\int_{\mathbb{T}^2} \beta(\Theta(t,x)) \  dx \leq \left(\lVert \nabla \eta \rVert_{L^\infty} \lVert U \rVert_{L^2} + \lVert F \rVert_{L^2}\right) \lVert \beta'(\Theta) \rVert_{L^2}.
$$
in the sense of distributions.
We now pick the convex, Lipschitz function $\beta=\beta_n \in C^1(\mathbb{R})$ defined as
\begin{align}
    \beta_n(x):=
    \begin{cases}
        \text{$|x|^2$} & \text{$|x| \leq n$} \\ 
        \text{$2n|x|-n^2$} & \text{$|x| > n $}.
    \end{cases}
\end{align}
We want to let $n \rightarrow \infty$. Observe that
 \begin{equation}
    \| \beta'_n(\Theta )\|_{L^2}\leq 2 \|\Theta\|_{L^2}\qquad \forall n\geq 1.
 \end{equation}
 Therefore, since $\Theta \in L^2$, we get
\begin{equation}
    \frac{1}{2}\frac{d}{dt}\int_{\mathbb{T}^2} |\Theta|^2 \ dx \leq\left( \lVert \nabla \eta \rVert_{L^\infty} \lVert U \rVert_{L^2} + \lVert F \rVert_{L^2}\right) \lVert \Theta \rVert_{L^2}.
\end{equation}
Then, for a.e. $t \in (0,\infty)$, applying  Gr\"onwall we deduce
\begin{equation}
    \lVert \tilde \theta(t) - \theta_j(t) \rVert^2_{L^2} \lesssim exp \left(\int^t_0 \lVert \nabla \theta_j\rVert_\infty + 1 \ ds \right) \Big[\lVert \theta_0 - \varphi_j \rVert_{L^2}^2 + \int^t_0 \lVert f(s)-g(s)\rVert_{L^2}^2 \ ds \Big]  
\end{equation}
\end{proof}
\section{Proof of The Main Theorem}

Let us outline the main steps of the proof.
 \begin{enumerate}
     \item[$\bullet$] \underline{Construction of the residual set $\mathcal{G}$} : We will follow the construction of the set of "fattened rationals" (as mentioned in \cite{galeati20262deulerequationswellposed}*{Remark 1.5}). We will choose initial data and forcings that can be approximated quantitatively by pairs of smooth functions forming a countable set that is dense in $L^2(\mathbb{T}^2) \times L^2_{\rm loc }([0,\infty) \times \mathbb{T}^2)$.  
     \item[$\bullet$] \underline{Construction of Cauchy sequences for solutions stemming from the residual set $\mathcal{G}$:} The aim here is to show that if we fix any pair $(\theta_0,f) \in \mathcal{G}$,  the sequence of initial data and forcings approximating $(\theta_0,f)$ coming from the previous step yields a Cauchy sequence in $C([0,\infty);L^2(\mathbb{T}^2)) \cap L^2_{\rm loc}([0,\infty) ; \dot H^\frac{1}{2}(\mathbb{T}^2))$ of solutions to \eqref{eq:SQG}. We will use the explicit quantitative estimates from the definition of $\mathcal{G}$ and Proposition \ref{prop: wsuniq}. The limit will  naturally be an element of $E(\theta_0,f)$. 
     \item[$\bullet$] \underline{Uniqueness of solutions stemming from the residual set $\mathcal{G}$:} We will prove that any $\tilde \theta \in E(\theta_0,f)$ where $(\theta_0,f) \in \mathcal{G}$ can be approximated by the Cauchy sequence constructed in the previous step, by applying the weak-strong uniqueness estimate from Proposition \ref{prop: wsuniq}.
 \end{enumerate}

\begin{proof}[Proof of Theorem \ref{T:gener}]
We will only prove part (I) of the theorem. The other two follow using the same type of arguments and are, therefore, left to the reader.

\underline{\textsc{Construction of the residual set }$\mathcal{G}$}:

Consider a countable set of smooth functions $\{\varphi_n\}_{n \geq 1}$ which is dense in $L^2(\mathbb{T}^2) $ and another countable set of smooth functions $\{g_k\}_{k \geq 1}$ dense in $ L^2_{\text{loc}}([0,\infty)\times  \mathbb{T}^2)$. Let $\theta_{n,k}$  be the global-in-time smooth solutions corresponding to the pair $(\varphi_n,g_k)$ to \eqref{eq:SQG} given by Lemma \ref{lemma: smooth} and define $C_{n,k}(t)$ to be the time-dependent  bound, 
\begin{equation} \label{gradientboundinthm}
    \sup_{0 \leq s \leq t} \lVert \nabla \theta_{n,k} (s)\rVert_{L^\infty} \leq C_{n,k}(t)
\end{equation}
for all $t \geq 0$  and for all $n,k \geq 1$. Now, let 
\begin{align}
    \mathcal{G}_{m,T} & := \bigcup_{n,k \geq 1}^\infty \Bigg\{(\theta_0,f) \in L^2(\mathbb{T}^2)\times L^2_{loc}([0,\infty) \times \mathbb{T}^2) \, \Big |   \\ & \big \lVert \theta_0 - \varphi_n \rVert_{L^2(\mathbb{T}^2)} + \lVert f - g_k \rVert_{L^2([0,T] \times \mathbb{T}^2)} < \frac{1}{m}exp\Big(-T\frac{C_{n,k}(T)+1}{2}\Big)  \Bigg \}   
\end{align}
for all positive integers $m,T$. Then, we define $\mathcal{G}_T :=  \cap_{m =1}^\infty \mathcal{G}_{m,T}$ and consequently $\mathcal{G} := \cap_{T=1}^\infty \mathcal{G}_T$. Since $\mathcal{G}_{m,T}$ is open in the product topology of $L^2(\mathbb{T}^2)\times L^2_{loc}([0,\infty) \times \mathbb{T}^2)$ and contains all possible pairs $(\varphi_n,g_k)_{n,k \geq 1}$, $\mathcal{G}_T$ is residual in $ L^2(\mathbb{T}^2)\times L^2_{loc}([0,\infty) \times \mathbb{T}^2)$ and, consequently, so is $\mathcal{G}$.

\underline{\textsc{Construction of Cauchy sequences for solutions stemming from the residual set} $\mathcal{G}$}:

Take any $(\theta_0,f) \in \mathcal{G}$. Then, for any fixed positive integer $T$, there exists a sequence of pairs $(\varphi_j,g_j) : = (\varphi_{n_j},g_{k_j})$ corresponding to the sequences of positive integers $\{n_j \},\{k_j\}$ such that  
\begin{equation}
    \lVert \theta_0 - \varphi_{j} \rVert_{L^2(\mathbb{T}^2)} + \lVert f - g_{j} \rVert_{L^2([0,T]\times \mathbb{T}^2)} < \frac{1}{j}e^{-T\frac{C_{n_j,k_j}(T)+1}{2}}.
\end{equation}
Let $\theta_j : =\theta_{n_j,k_j}$ be the unique smooth solution of \eqref{eq:SQG} with initial datum $\varphi_j$ and force $g_j$. We now want to derive a bound to show that the sequence $\{\theta_j\}_j$ is Cauchy in the spaces $C^0([0,T];L^2(\T^2))$ and $L^2 ([0,T];\dot H^\frac{1}{2}(\T^2))$. For this purpose, we fix the different positive integers $j_1,j_2$ and use the shorthand notation $\theta_q := \theta_{j_q}$ for $q=1,2$. Then, applying Proposition \ref{prop: wsuniq} for almost all times up to $T$, we get the bound
\begin{equation}
    \sup_{s \in [0,T]} \lVert \theta_{1}(s) - \theta_{2}(s) \rVert_{L^2}^2 +  \int^T_0 \lVert \theta_{1}(t) - \theta_{2}(t) \rVert_{\dot H^\frac{1}{2}}^2 \ dt \lesssim \max\left\{\frac{1}{j_1},\frac{1}{j_2}\right\} \label{eq : finalCauchybound}
\end{equation}
where the final omitted constant does not depend on the indices $j_1,j_2$. This shows that the sequence $\{\theta_j\}_j$ is Cauchy in both $ C([0,T];L^2(\mathbb{T}^2)) $ and $ L^2([0,T]; \dot H^{\frac{1}{2}}(\mathbb{T}^2))$. Therefore, the sequence has a unique limit $\theta \in  C([0,T];L^2(\mathbb{T}^2)) \cap L^2([0,T]; \dot H^{\frac{1}{2}}(\mathbb{T}^2))$. Using the strong convergence in both spaces, it is clear that $\theta$ solves the equation distributionally and satisfies \eqref{eq: en eq} up to time $T$. Since $T>0$ is arbitrary and the force $f$ is locally $L^2$ in time, we have that $\theta \in E(\theta_0,f)$.

\underline{\textsc{Uniqueness of solutions stemming from the residual set }$\mathcal{G}$}:

Take any $ \tilde \theta \in E(\theta_0,f)$. Consider again the approximating sequence $\theta_j$ for $\theta$ from the previous part. By Proposition \ref{prop: wsuniq} and bounds from the first part, for a.e. $t \in (0,\infty)$
\begin{equation}
    \lVert \tilde \theta(t) - \theta_j(t) \rVert^2_{L^2} \lesssim exp \left(\int^t_0 \lVert \nabla \theta_j\rVert_\infty + 1\right) \Big[\lVert \theta_0 - \varphi_j \rVert_{L^2}^2 + \int^t_0 \lVert f(s)-g(s)\rVert_{L^2}^2 \ ds \Big] \lesssim \frac{1}{j} 
\end{equation}
where the last omitted constant is independent of $j$.  
By letting  $j \rightarrow \infty$, we deduce $\tilde \theta(t) = \theta(t)$  for almost every $t \geq 0$.
\end{proof}

\section{Final comments}\label{S:comments}

A relevant quantity for \eqref{eq:SQG} is the $\dot H^{-\frac12}(\T^2)$ norm of the solution, i.e. the Hamiltonian. Formally, the solutions of the equation have the Hamiltonian balance 
 \begin{equation}
     \frac{1}{2}\frac{d}{dt}\lVert \theta(t) \rVert^2_{\dot H^{-\frac12}} + \lVert \theta (t) \rVert_{L^2}^2 = \langle f(t),\theta (t)\rangle_{\dot H^{-\frac12}}. \label{eq: Hamiltonian eq}
 \end{equation}
 Similarly to the Leray type weak solutions we considered in Definition \ref{def : Leray}, there exist Leray weak solutions for \eqref{eq:SQG} in the class $L^\infty_{\text{loc}}([0,\infty) ; \dot H^{-\frac12}(\mathbb{T}^2)) \cap L^2_{\text{loc}}([0,\infty) \times \mathbb{T}^2)$  stemming from every initial data $\theta_0 \in \dot H^{-\frac12}(\mathbb{T}^2)$ and force $f \in  L^2_{\text{loc}}([0,\infty);\dot H^{-\frac{1}{2}}(\mathbb{T}^2))$,  satisfying \eqref{eq: Hamiltonian eq}. These were constructed originally in \cite{Marchand2007} (see also \cite{DeRosaY} for recent refinements). Therefore, a natural question is whether Theorem \ref{T:gener} extends to this setting. Clearly, $C^\infty(\mathbb{T}^2)$ is dense in $\dot H^{-\frac{1}{2}}(\mathbb{T}^2)$. The slightly more delicate issue is in establishing the weak strong uniqueness as in Proposition \ref{prop: wsuniq}. It turns out that the scheme we applied in the proof of Proposition \ref{prop: wsuniq} doesn't work. The problem is that the we do not have the "extra room" of $\frac12$ regularity for applying DiPerna-Lions type estimate to get rid of the commutator anymore. Yet, combining the work of Marchand \cite{MARCHAND20081346} with Isett and Ma \cite{IsettMa}, it is straightforward to establish a (slightly weaker) weak-strong uniqueness estimate in this setting. Mainly, we have the following estimate.
 \begin{proposition} \label{prop: wsuniqsob}
Fix a pair of initial data and force $(\theta_0,f) \in \dot H^{-\frac{1}{2}}(\mathbb{T}^2 ) \times  L^2_{\text loc}([0,\infty) ; \dot H^{-\frac{1}{2}} (\mathbb{T}^2))$ and take any corresponding Leray type $\dot H^{-\frac{1}{2}}$ weak solution  $\theta$. If $\eta $ is the unique smooth solution of \eqref{eq:SQG} corresponding to a (possibly different) pair of initial data and force $(\eta_0,g)  \in C^\infty(\mathbb{T}^2) \times C^\infty([0,\infty) \times \mathbb{T}^2)$, the following inequality holds.
    \begin{equation}
    \lVert  \theta(t) - \eta(t) \rVert^2_{\dot H^{-\frac{1}{2}}} \lesssim exp \left(\int^t_0 \lVert \nabla \mathcal{R} \eta(s) \rVert_{L^\infty}  +1 \ ds \right) \Big[\lVert \theta_0\rVert^2_{\dot H^{-\frac{1}{2}}} - \lVert \eta_0 \rVert_{\dot H^{-\frac{1}{2}}}^2 + \int^t_0 \lVert f(s)-g(s)\rVert_{\dot H^{-\frac{1}{2}}}^2 \ ds \Big] 
\end{equation} for a.e. $t >0$, where $\mathcal{R}:= \nabla(-\Delta)^{-\frac{1}{2}}$ is the standard Riesz transform.
\end{proposition} 
\begin{proof}[Sketch of the Proof]
    We apply the inequality used in the proof of \cite{MARCHAND20081346}*{Theorem 1.3} to get
    \begin{align}
         \lVert \theta(t)-\eta(t)\rVert_{\dot H^{-\frac{1}{2}}}^2 \lesssim \lVert \theta_0\rVert^2_{\dot H^{-\frac{1}{2}}} - \lVert \eta_0 \rVert_{\dot H^{-\frac{1}{2}}}^2 +  \int^t_0 \Big | \int_{\mathbb{T}^2}(\theta-\eta)\mathcal{R^\perp(\theta-\eta)} \mathcal{R\eta} \ dx \Big | \ ds  & \\ + \int^t_0 \lVert f-g \rVert_{\dot H^{-\frac{1}{2}}}\lVert\theta-\eta\rVert_{\dot H^{-\frac{1}{2}}}  \ ds.
    \end{align}
    Applying \cite{IsettMa}*{Theorem 4} and integral version of Gr\"onwall, we get the desired inequality.
\end{proof}
 Due to the failure of Calderón–Zygmund estimate at the endpoint $L^\infty$, we cannot simply drop the Riesz transform appearing at the exponential in the estimate. Yet, $\mathcal{R}\eta$ is still smooth. Hence, we can apply the same scheme of the proof of Theorem \ref{T:gener} to establish an analogous version of generic uniqueness for Leray type $\dot H^{-\frac{1}{2}}$ weak solutions.

 Furthermore, as already pointed out in \cite{galeati20262deulerequationswellposed} when dealing with the incompressible Euler equations, the method only uses the two main ingredients described above. These are the global well-posedness for a countable dense set of data (e.g. smooth ones) and a quantitative stability estimate (see Lemma \ref{lemma: smooth}).  In particular, it does not heavily rely on the particular structure of the PDE itself. Therefore, the very same argument can be applied to other 2D models such as IPM with critical dissipation or the critical dissipative generalized SQG as long as one has the necessary ingredients.

    Immediately related to the previous point, one interesting question is that whether this method can be applied to a more extensive class of problems, for example the ones coming from 3D models. For instance, it was proved in \cite{10.4007/annals.2022.196.1.3} that there exists a force $f$ such that,  for the zero initial datum, the solution map for the 3D incompressible Navier--Stokes equations bifurcates instantaneously at time $t=0$, in turn establishing non-uniqueness of Leray solutions in the forced setting. It is currently an open question whether this instability phenomenon is generic or not. More precisely, in the case the initial datum is identically zero, it is not clear whether the set of forcings exhibiting non-uniqueness is topologically large in $L^2_{\text{loc}}([0,\infty)\times \mathbb{T}^2)$. However, we notice that the argument from \cite{galeati20262deulerequationswellposed} (i.e. the one that was used in the current paper) does not apply neither with respect to the initial data nor with respect to the external forcing. Indeed, the time of existence for Leray solutions to the 3D Navier--Stokes equations is approximately $\frac{c}{\lVert \nabla u_0\rVert^4_{L^2}}$ (see for instance \cite{Bedrossian2022TheMA}) and, consequently, starting from any approximation scheme for a given $L^2(\T^2)$ initial datum, the time of existence of a smooth solution might collapses to $0$ as the approximation gets finer. On the other hand, in the other case in which the initial datum is zero and the goal is to prove residuality with respect to the external forcing, the method  breaks down in view of finite time blowups \cite{OpenAI}.

\bibliographystyle{plain} 
\bibliography{biblio}

\end{document}